\documentclass[a4paper,12pt]{amsart}
\usepackage{amsmath,amssymb,amsthm,indentfirst}
\usepackage[hidelinks]{hyperref}
\hypersetup{pdftitle={POLYNOMIAL SELF-MAPS OF THE EVEN-DIMENSIONAL SPHERE OF EVERY DEGREE}}

\makeatletter
\@namedef{subjclassname@2020}{{\rm2020} Mathematics Subject Classification}
\makeatother

\newcommand{\R}{\mathbb R}
\newcommand{\C}{\mathbb C}
\newcommand{\Z}{\mathbb Z}
\newcommand{\mi}{\mathrm i}
\newcommand{\dif}{\mathrm d}
\newcommand{\alg}{\mathrm{alg}}
\DeclareMathOperator{\RE}{Re}
\DeclareMathOperator{\IM}{Im}
\newtheorem{thm}{Theorem}[section]
\newtheorem{cor}[thm]{Corollary}
\newtheorem{lem}{Lemma}[section]
\numberwithin{equation}{section}
\allowdisplaybreaks

\title[Polynomial self-maps of the even-dimensional sphere]{\textbf{The Wood problem on polynomial maps from a sphere to itself}}

\author[Chao Qian]{Chao Qian}\address{School of Mathematics and Statistics, Beijing Institute of Technology, Beijing
100081, P.R. China}
\email{6120150035@bit.edu.cn}
\author[Z. Z. Tang]{Zizhou Tang}\address{Chern Institute of Mathematics $\&$ LPMC, Nankai University, Tianjin 300071, P. R. China}
\email{zztang@nankai.edu.cn}
\thanks {The project is partially supported by the NSFC (No.12371048), and Nankai Zhide Foundation. %, and the Fundamental Research Funds for the Central Universities (No. 2233300002)
}

\subjclass[2020]{55M25, 14P25, 55Q40.}
\keywords{Polynomial maps of spheres, Brouwer degree, approximation.}

\begin{document}
\begin{abstract}
In 1968, R. Wood (Invent. Math.) asked whether the unit two-sphere admits a
polynomial self-map of Brouwer degree two. He asked it again in 1993. We answer this question
affirmatively by constructing a quartic polynomial self-map of
Brouwer degree two on every standard sphere $S^{2n}$, $n\geq1$.
More generally, we realize every integer as the Brouwer degree of
a polynomial self-map of $S^{2n}$. For fixed $n$, we show that the least
algebraic degree among such maps of Brouwer degree $d$ is of
order $|d|^{1/n}$ as $|d|\to\infty$.
Finally, we prove that polynomial
self-maps of $S^{2n}$ are $C^\infty$-dense, strengthening the theorem
of Bochnak and Kucharz on approximation by regular maps.
%The
%approximants can be chosen to have any sufficiently large algebraic
%degree attainable in the given homotopy class.
\end{abstract}
\maketitle

\section{\textnormal{\textbf{Introduction}}}

A self-map $f$ of the unit sphere $S^m\subset\R^{m+1}$ is
\emph{polynomial} if it extends to a polynomial map
$F:\R^{m+1}\to\R^{m+1}$. Write $\deg f$ for its Brouwer degree
and $\deg_{\alg} f$ for its \emph{algebraic degree}, the least
possible maximum degree of the components of $F$.

Which elements of $\pi_m(S^m)$ admit polynomial representatives?
Wood \cite[Theorem~1]{W68} realized every integer for odd $m$.
For even $m$ he singled out degree two on $S^2$
\cite[p.~491]{W93}. Turiel \cite[Theorem~1(a)]{T07} realized
every odd $d$ on $S^{2n}$ by homogeneous polynomials of degree
$2|d|-1$. Golasi\'nski and G\'omez Ruiz \cite[p.~851]{GG11}
noted that even degrees remained open on $S^2$. We answer
Wood's question in every even dimension.

\begin{thm}\label{main}
For all $n\geq1$ and $d\in\Z$ there is a polynomial self-map $f_d$
of the standard sphere $S^{2n}$ with $\deg f_d=d$. The maps can be
chosen so that
\[
 \deg_{\alg} f_d=
 \begin{cases}
  2|d|-1,&d\ \text{odd},\\
  2|d|,&d\ \text{even}.
 \end{cases}
\]
\end{thm}

These equalities concern the particular representatives $f_d$.
For nonzero even $d$ no homogeneous representative exists.
Indeed, if all components are homogeneous of the same odd degree,
then $f(-x)=-f(x)$ and $\deg f$ is odd. If the common degree
is even, then $f$ factors through $\R P^{2n}$ and $\deg f=0$
\cite[Proposition~2.6]{GG02}. This excludes eigenmaps (harmonic maps
of constant energy density), which are given by harmonic homogeneous
polynomials of a common degree \cite[Chapter~VIII, Corollary~1.10]{ER93}.

Turiel \cite[Theorem~1(b)]{T07} realized even degrees using other
algebraic models of the source sphere. See also
\cite[Theorem~2.2.7]{G24}. The choice of model matters. Bochnak and
Kucharz \cite[Theorem~1]{BK88} constructed a nonsingular real
algebraic model of $S^{2n}$ from which every regular map to the
standard $S^{2n}$ is null-homotopic.

Bochnak and Kucharz \cite[Theorem~2.4(ii)]{BK88} also proved that
every regular map $X\times S^k\to S^{2n}$ is null-homotopic if $k$
is odd and $X$ is a compact connected nonsingular affine real algebraic
variety of dimension $2n-k$. Taking $k=1$ and $X=(S^1)^{2n-1}$ shows
that replacing the source in Theorem~\ref{main} by the standard torus
$T^{2n}$ reduces the set of Brouwer degrees from $\Z$ to $\{0\}$.
For polynomial maps $T^m\to S^m$, Loday \cite[Theorem~1]{L73} had
already proved this vanishing for every $m\geq2$.

For even $d>0$, we start with a polynomial map $Y$ of degree $1-d$
fixing the north pole $e$. Reflecting $Y(x)$ in $(x-e)^\perp$
changes the degree to $d$ by Lemma~\ref{reflection}. A factor
$1-\langle x,e\rangle$ in the horizontal components of $Y$
cancels the denominator of the reflection.

For $m=2n$ and $d\in\Z$ let $D_m(d)$ be the minimum of
\[
 \mathcal D_m(d)=\{\deg_{\alg} f\mid f:S^m\to S^m
               \text{ is polynomial},\ \deg f=d\}.
\]
Clearly $D_m(0)=0$ and $D_m(-d)=D_m(d)$.

\begin{thm}\label{bounds}
Let $m=2n\geq2$. For every nonzero integer $d$,
\begin{equation}\label{mainestimate}
 \lceil |d|^{1/n}\rceil\leq D_{2n}(d)
 \leq \min\{2|d|-\eta_d,\,4n|d|^{1/n}\},
\end{equation}
where $\eta_d=1$ for odd $d$ and $\eta_d=0$ for even $d$.
In particular, $D_{2n}(d)\asymp_n |d|^{1/n}$.

Every polynomial self-map of $S^m$ of algebraic degree two has
Brouwer degree zero. We have $D_m(1)=1$ and $3\leq D_m(2)\leq4$.
If $m$ is a power of two, then
\begin{equation}\label{introparity}
 \deg_{\alg} f\equiv\deg f\pmod 2
\end{equation}
for every polynomial self-map $f$ of $S^m$. In particular,
$D_m(2)=4$ in these dimensions.
\end{thm}

For $D=\deg_{\alg}f$, the dilatation estimate of Peng and Tang
\cite[Theorem~1.1]{PT02} gives $|\deg f|\leq D^{2n}$ by integration.
In Section~\ref{lower} we obtain $|\deg f|\leq D^n$ by intersecting
the graph on a complex quadric with products of linear spaces.
At infinity, a correspondence yields \eqref{introparity} both by
Karpenko's theorem \cite{Ka00} and by a topological argument on
a real Grassmannian.

The inequality $\deg_{\alg}f\geq|\deg f|$ on $S^2$ fails in
every higher even dimension.
For instance, polynomial joins give $D_{2n}(15)\leq13$ for $n\geq2$.
Joins multiply Brouwer degrees at an additive cost in the degrees
of the defining forms. To attain the exponent in \eqref{mainestimate}
for all integers, including primes, we combine joins with
reflections in Section~\ref{growth}.

Peng and Tang \cite{PT99} represented certain homotopy classes
by entire rational maps between spheres. Such maps, also called
\emph{regular maps}, may have denominators that never vanish on
the real sphere.
Complex polynomial maps of affine quadrics \cite[Theorem~3]{ABH26}
need not preserve the real locus. See \cite[pp.~64--66]{GG02}
for examples of both phenomena in degree two.

For $k=1,2,4$, regular maps $S^m\to S^k$ are dense in
$C^\infty(S^m,S^k)$ (see Bochnak, Coste and Roy
\cite[Section~13.3]{BCR98}). In 2022, Bochnak and Kucharz
\cite[Theorem~1.6]{BK22} proved that for every $m\geq1$ the regular
self-maps of $S^m$ are $C^\infty$-dense (see also \cite{BaK25}).
Does this remain true for polynomial self-maps?

On $S^1$ even uniform approximation fails. Since $\bar z=z^{-1}$
on the unit circle, every polynomial self-map is a Laurent polynomial
$P(z)$. The equality $P(z)\overline{P(1/\bar z)}=1$ on $S^1$ is an
identity in $\C[z,z^{-1}]$. Thus $P$ is a unit, so $P(z)=az^k$
with $|a|=1$ and $k\in\Z$. As $\deg P=k$, every degree occurs
and all polynomial self-maps of degree zero are constant. Consider
the nonconstant regular self-map
\[
 x+\mi y\longmapsto \frac{1-x^2+2\mi x}{1+x^2}.
\]
It factors through $[-1,1]$ and hence has degree zero. Since
sufficiently close maps are homotopic, any sequence of polynomial
self-maps converging uniformly to it would eventually consist of
constant maps, a contradiction.

In even dimensions we can strengthen the Bochnak--Kucharz theorem.

\begin{thm}\label{density}
For every $n\geq1$, each smooth self-map of $S^{2n}$ is a
$C^\infty$ limit of polynomial self-maps.
\end{thm}

By \eqref{denseorbit}, the orbit of any polynomial self-map under
the polynomial rotations of Section~\ref{approx} is $C^\infty$-dense
in its homotopy class. We can also prescribe any sufficiently large
algebraic degree attainable in that class.

For $\epsilon=0,1$ let $D_m^\epsilon(d)$ be the least element of
$\mathcal D_m(d)$ congruent to $\epsilon$ modulo two, with value
$+\infty$ if no such element exists. By Theorem~\ref{main},
$D_m^\epsilon(d)<\infty$ whenever $\epsilon\equiv d\pmod2$.

\begin{cor}\label{exact}
Let $m=2n\geq2$ and $d\in\Z$. Then
\[
 \mathcal D_m(d)=
 \bigcup_{\epsilon:\,D_m^\epsilon(d)<\infty}
 \{D_m^\epsilon(d)+2j\mid j=0,1,2,\ldots\}.
\]
Let $f:S^m\to S^m$ be smooth of degree $d$ and $\mathcal U$ a
$C^\infty$ neighborhood of $f$. There is an integer
$L_0=L_0(f,\mathcal U)$ such that for every $L\in\mathcal D_m(d)$
with $L\geq L_0$ there is a polynomial map $g\in\mathcal U$
with $\deg g=d$ and $\deg_{\alg}g=L$.
In particular this holds for every sufficiently large $L\equiv d\pmod2$.
\end{cor}

For $m$ a power of two the spectrum is $D_m(d)+2\Z_{\geq0}$.
For even $m$ with $16\nmid m$ and $m\notin\{2,4,8\}$,
Section~\ref{parityfail} gives both parities in every class, so
every sufficiently large degree can be prescribed. In particular,
$\mathcal D_6(0)=\{0,2,3,4,\ldots\}$.

\enlargethispage{18pt}
To our knowledge, both the order of growth in \eqref{mainestimate}
for all integers and smooth approximation with prescribed sufficiently
large attainable algebraic degree are new for standard real
even-dimensional spheres.

Section~\ref{all} proves Theorem~\ref{main} by explicit construction.
Section~\ref{lower} gives the lower bound in \eqref{mainestimate}
and two proofs of \eqref{introparity}. In Section~\ref{growth} we combine
polynomial joins, which multiply Brouwer degrees at an additive cost
in the degrees of the defining forms, with reflections to obtain the
upper bound for all integers, including primes. Section~\ref{approx} proves
Theorem~\ref{density} and Corollary~\ref{exact} using polynomial
rotations. Section~\ref{parityfail} shows how parity can fail in
higher dimensions.

\section{Polynomial self-maps of prescribed Brouwer degree}\label{all}

\subsection{Reflection and degree}
Let $e$ be the north pole of $S^m$, $m\geq1$. For $x\ne e$ the
reflection $R_x$ in $(x-e)^\perp$ interchanges $x$ and $e$.

\begin{lem}\label{reflection}
If $Y:S^m\to S^m$ is continuous and $Y(e)=e$, then
$F(x)=R_xY(x)$ for $x\ne e$, $F(e)=e$, defines a continuous map
of degree $1-\deg Y$.
\end{lem}

\begin{proof}
On $M=((S^m\setminus\{e\})\times S^m)\cup\{(e,e)\}$ put
$T(x,y)=R_xy$ for $x\ne e$ and $T(e,e)=e$. Since
$|T(x,y)-x|=|y-e|$, $T$ is continuous. Cover $M$ by the relatively
open sets $U=\{y\ne-e\}$ and $V=\{x\ne e\}$. Contracting the
second variable to $e$ in $U$ and the first to $-e$ in $V$ gives
deformation retractions onto the images of
\[
 i_1(x)=(x,e),\qquad i_2(y)=(-e,y),
\]
respectively. Since $U\cap V=(S^m\setminus\{e\})\times
(S^m\setminus\{-e\})$ is contractible, reduced Mayer--Vietoris
gives a basis $(i_1)_*[S^m],(i_2)_*[S^m]$ of $H_m(M;\Z)$,
also for $m=1$. The projections give the coordinates in this basis,
so the graph $\Gamma_Y(x)=(x,Y(x))$ represents $(1,\deg Y)$.
As $T\circ i_1$ is the identity and $T\circ i_2$ is the linear reflection
$R_{-e}$ on the sphere, $F=T\circ\Gamma_Y$ has degree $1-\deg Y$.
\end{proof}

Write $x=(v,Z)\in S^{2n}\subset\C^n\oplus\R$ and
$t=(1-Z)/2$, so $|v|^2=4t(1-t)$. All inner products are real.
For $Y=(tV,A)$ and $x\ne e$ we have
\begin{equation}\label{cancel}
 R_xY=Y-\frac{\langle x-e,Y\rangle}{1-Z}(x-e)
     =Ax+t(V,0)-\tfrac12\langle v,V\rangle(x-e).
\end{equation}
Thus the factor $t$ makes the reflection polynomial whenever $V,A$
are polynomial.

\subsection{The equator and the latitude polynomial}\label{lat}
For $v=(a,b)\in\R\oplus\R^{2n-1}$ and $k\geq1$ use the power map
of Peng and Tang \cite[Theorem~2.4]{PT02},
\begin{equation}\label{power}
 W_k(v)=\left(\RE((a+\mi|b|)^k),\,
             \frac{\IM((a+\mi|b|)^k)}{|b|}\,b\right).
\end{equation}
The quotient is polynomial in $a,|b|^2$ by expansion, including
at $b=0$. Thus $W_k$ is homogeneous of degree $k$ and
$|W_k(v)|=|v|^k$. On $S^{2n-1}$ its degree is $k$. Indeed,
$(\cos\theta,\sin\theta\,u)$ goes to $(\cos k\theta,\sin k\theta\,u)$.
For $n>1$ all $k$ branches preserve orientation since a reversal
of the polar angle is accompanied by the antipodal map on $S^{2n-2}$.
Pairing successive real coordinates identifies $\R^{2n}$ with
$\C^n$. On the first complex axis $W_k$ is the power $v_1\mapsto v_1^k$,
which also gives the degree when $n=1$.

Fix $d>0$. Put $\varepsilon=0$ for odd $d$ and $\varepsilon=1$
for even $d$, so $k=d-\varepsilon$ is positive and odd. We
need a latitude function whose horizontal radius contains the
factor $t^\varepsilon$ in addition to $|v|^k$. To this end set
\begin{equation}\label{integral}
 B(t)=c\int_0^t s^{k+2\varepsilon-1}(1-s)^{k-1}\dif s,
 \qquad B(1)=1.
\end{equation}
Both exponents are even, so $B$ is strictly increasing on $\R$
and has degree $2d-1$. The polynomials $B/t^{k+2\varepsilon}$ and
$(1-B)/(1-t)^k$ are positive on $\R$ by monotonicity, with values
$c/(k+2\varepsilon)$ and $c/k$ at the respective removable points.
Their product has degree $2d-2$. Pairing its conjugate roots
with multiplicities gives
\begin{equation}\label{P}
 B(1-B)=t^{k+2\varepsilon}(1-t)^k|P(t)|^2,
 \qquad P\in\C[t],\quad \deg P=d-1.
\end{equation}
For odd $d$, symmetry gives $1-2B((1-Z)/2)=Z\alpha(1-Z^2)$ with
$\deg\alpha\leq k-1$. Substituting $Z=\sqrt{1-u}$ and using
$B(t)=O(t^k)$ at zero shows that $\alpha$ is the Taylor polynomial
of $(1-u)^{-1/2}$ through order $k-1$ at zero, as in Turiel
\cite[proof of Theorem~1(a)]{T07}.

\subsection{The construction}
\begin{proof}[Proof of Theorem~\ref{main}]
Let $C$ conjugate the first complex coordinate and fix the others.
With $P(t)$ acting by complex scalar multiplication, set
\begin{equation}\label{Y}
 V=2^{1-k}P(t)C^\varepsilon W_k(v),\qquad
 A=1-2B(t),\qquad Y=(t^\varepsilon V,A).
\end{equation}
By \eqref{P},
\[
 |t^\varepsilon V|^2
 =2^{2-2k}t^{2\varepsilon}|P(t)|^2[4t(1-t)]^k
 =4B(1-B)=1-A^2.
\]
Thus $Y$ maps the sphere to itself and fixes both poles. Write
$v=2\sqrt{t(1-t)}\,u$ away from the poles, and choose a continuous
argument $\psi$ of the nonvanishing polynomial $P$ on $[0,1]$.
For $B_s=(1-s)B+st$, $0\leq s\leq1$, the maps
\[
 \left(2\sqrt{B_s(1-B_s)}\,e^{\mi(1-s)\psi(t)}
                 C^\varepsilon W_k(u),\,1-2B_s\right)
\]
deform $Y$ to the suspension of $C^\varepsilon W_k|_{S^{2n-1}}$.
The horizontal length tends to zero uniformly in $s$ at either pole.
Hence $\deg Y=(-1)^\varepsilon k$.

For odd $d$ take $f_d=Y$. For even $d$ put
\begin{equation}\label{even}
 f_d(x)=Ax+t(V,0)-\tfrac12\langle v,V\rangle(x-e).
\end{equation}
This equals $R_xY(x)$ off $e$ by \eqref{cancel} and fixes $e$.
Thus $\deg f_d=1+k=d$ by Lemma~\ref{reflection}. In particular,
for $d=2$ we obtain a quartic by taking in \eqref{even}
\[
 A=1-2t^3,\qquad V=-(1-\bar\omega t)Cv,\qquad
 \omega=\exp(2\pi\mi/3),
\]
since $B=t^3$ and $|1-\omega t|^2=1+t+t^2$.

Since $\deg V\leq k+d-1$ and $\deg A=2d-1$, the coordinate
degrees are at most $2d-1$ for odd $d$ and $2d$ for even $d$.
To prove equality, restrict to the invariant two-sphere in the first
complex coordinate and the $Z$-axis, and average the last coordinate
over $v_1=\sqrt{1-Z^2}\,e^{\mi\theta}$. A polynomial of degree
$D$ averages to a polynomial in $Z$ of degree at most $D$,
since $v_1^a\bar v_1^b Z^c$ averages to zero unless $a=b$, when
it gives $(1-Z^2)^aZ^c$. For odd $d$ the average is $A$. For even
$d$ the last coordinate is $AZ+t\langle v,V\rangle$ and
$V_1=2^{1-k}P(t)\bar v_1^k$. The term
$\langle v,V\rangle=\RE(v_1\bar V_1)$ has frequency $k+1$,
so the average is $AZ$.
These polynomials have degrees $2d-1$ and $2d$, respectively.
A constant realizes $d=0$, and a target reflection reverses the
Brouwer degree while preserving the algebraic degree.
\end{proof}

\noindent\textit{Remark (Field of definition).}
The maps may be defined over the real algebraic numbers. Indeed,
$B$ has rational coefficients, so choosing $P$ in \eqref{P} with
positive leading coefficient gives algebraic coefficients. Use
$e$ for degree zero and a coordinate reflection for negative degrees. For
related questions see \cite[Remark~2.3]{GG11} and
\cite[Example~2.9 and Remark~2.10]{GG14}.

\smallskip
\noindent\textit{Remark (Polynomial lift).}
For $d>0$ write $f_d$ also for its restriction to the invariant
two-sphere above. Let $h:S^3\to S^2$ be the Hopf map
$h(z,w)=(2z\bar w,|z|^2-|w|^2)$. For a suitable choice of $P$,
$f_d\circ h$ admits a polynomial lift through $h$. Factor the
two positive quotients in Section~\ref{lat} separately to get
\[
 1-B=(1-t)^k|P_0|^2,\qquad B=t^{k+2\varepsilon}|P_1|^2,
 \qquad P_0,P_1\in\C[t].
\]
Choose $P=P_0\overline{P_1}$ for odd $d$ and
$P=-\overline{P_0}P_1$ for even $d$. For $(z,w)\in S^3$ and
$t=|w|^2$ put
\[
 \xi=z^kP_0(t),\quad\eta=w^{k+2\varepsilon}P_1(t),\qquad
 \Phi_d(z,w)=
 \begin{pmatrix}z&-\bar w\\ w&\bar z\end{pmatrix}^{\!\varepsilon}
 \binom{\xi}{\eta}.
\]
Since $|\xi|^2=1-B$ and $|\eta|^2=B$, the vector has norm one.
The unitary matrix raised to the power $\varepsilon$ has columns
of weights $\varepsilon,-\varepsilon$ under the circle action.
Thus the polynomial map $\Phi_d:S^3\to S^3$
satisfies $\Phi_d(\lambda z,\lambda w)=\lambda^d\Phi_d(z,w)$
for $|\lambda|=1$. With $(v,Z)=h(z,w)$, \eqref{Y} gives
$2\xi\bar\eta=V$ for odd $d$ and $2\xi\bar\eta=-\bar w^2\bar V$
for even $d$. Hence $h(\Phi_d)=(V,A)$ in the odd case. In the even
case multiplication gives
\begin{align*}
 h(\Phi_d)
 &=\big(Av+2z^2\xi\bar\eta-2\bar w^2\bar\xi\eta,\,
                 AZ-4\RE(zw\xi\bar\eta)\big)\\*
 &=\big(Av+t^2V-\tfrac14v^2\bar V,\,AZ+t\RE(v\bar V)\big).
\end{align*}
To compare with \eqref{even}, use $|v|^2=4t(1-t)$ to write its
horizontal component as
\begin{align*}
 Av+tV-\tfrac12\RE(v\bar V)v
 &=Av+\big(t-\tfrac14|v|^2\big)V-\tfrac14v^2\bar V\\*
 &=Av+t^2V-\tfrac14v^2\bar V.
\end{align*}
Thus $h\circ\Phi_d=f_d\circ h$ in both cases.

\section{The complex quadric, lower bounds and parity}\label{lower}

Henceforth $m=2n\geq2$, $N=m+1$ and $Q(x)=\sum_{i=1}^N x_i^2$.

\subsection{The leading term}
The ideal of polynomials vanishing on $S^m$ is $(Q-1)$, even
over $\C$. Indeed, division by $Q-1$ in $x_N$ leaves a remainder
$A(x')x_N+B(x')$, where $x'=(x_1,\ldots,x_{N-1})$. Substituting
$x_N=\pm\sqrt{1-|x'|^2}$ on the open unit ball gives $A=B=0$.
Thus $S^m$ is Zariski dense in the complex affine quadric.

Let $F$ of degree $D$ represent a nonzero vector or matrix field
on the sphere, and let $F_D$ be its top homogeneous part. Then
\begin{equation}\label{minimal}
 D\text{ is minimal}\quad\Longleftrightarrow\quad
 F_D\not\equiv0\pmod Q .
\end{equation}
Indeed, if $F_D=QB$, replace $F_D$ by $B$. Conversely, compare
leading terms in the difference with a lower degree representative,
entry by entry. The ring modulo $Q$ is a domain since $Q$ has
rank $N\geq3$ and hence is irreducible even over $\C$.

\subsection{The graph estimate}\label{graph}
Let $f:S^m\to S^m$ be polynomial of Brouwer degree $d$ and
algebraic degree $D>0$. A minimal representative $F$ satisfies
$Q(F)-1\in(Q-1)$, so it maps the affine quadric into itself.
Put
\[
 X=\{[x:w]\in\C P^{m+1}\mid Q(x)=w^2\},\qquad H=X\cap\{w=0\}.
\]
Homogenizing $F$ to degree $D$ gives the rational map
$T=[F^h:w^D]:X\dashrightarrow X$. By \eqref{minimal} its defining
tuple is generically nonzero on $H$. Let $\Gamma\subset X\times X$
be the closure of the affine graph, with projections $p,q$ in that
order. It is integral of complex dimension $m$, and $p$ is an
isomorphism over the domain of $T$. For $h=[H]$ put
\[
 \delta_j=\tfrac12\int_\Gamma p^*h^{m-j}q^*h^j,\qquad 0\leq j\leq m,
\]
where the pairing is with the fundamental cycle of $\Gamma$.

\begin{lem}\label{middle}
We have $|d|\leq\delta_n\leq D^n$.
\end{lem}

\begin{proof}
Let $\sigma$ be the Poincar\'e dual of the oriented real locus
$i:\Sigma=X(\R)=S^m\hookrightarrow X$. The normal bundle is
$\mi T\Sigma$, so $\big|\int_X\sigma^2\big|=\chi(S^m)=2$.
Also $\int_X\sigma h^n=0$ since $\Sigma$ misses $H$.

Cutting $X$ by $x_{2j}=\mi x_{2j-1}$, $1\leq j\leq n$, gives
two linear $n$-planes $L_\pm$ defined by $x_N=\pm w$, each with
multiplicity one. Their duals $\alpha,\beta$ satisfy
$\alpha+\beta=h^n$. We claim that $\sigma=\pm(\alpha-\beta)$.
Indeed, both planes meet $H$ transversely along the same complex
$(n-1)$-plane. Their difference therefore maps to zero under
\[
 H_m(X;\Z)\longrightarrow H_m(X,X\setminus H;\Z)
                   \simeq H_{m-2}(H;\Z),
\]
where the Thom isomorphism gives intersection with $H$.
Now $X\setminus H$ retracts onto $\Sigma$, as its points have the
form $\sqrt{1+|b|^2}\,u+\mi b$ with $u\in S^m$, $b\perp u$.
Exactness gives $[L_+]-[L_-]=c[\Sigma]$ for some $c\in\Z$.
Each plane meets $\Sigma$ at one pole, transversely since the
linear equations admit no common nonzero real tangent vector
there. The two signs are opposite by $\int_X\sigma h^n=0$.
Intersection with $\Sigma$ now gives $|c|=1$.

For $a,b\in\{\alpha,\beta\}$ put $M_{ab}=\int_\Gamma p^*a\,q^*b$.
Represent $\sigma$ in the first factor by a Thom class supported
in a tubular neighborhood of $\Sigma$ in $X\setminus H$. There $p$
is an isomorphism and $q\circ p^{-1}\circ i=i\circ f$. Hence
\[
 \int_\Gamma p^*\sigma\,q^*\sigma
 =\int_\Sigma f^*i^*\sigma=d\int_X\sigma^2 .
\]

The connected group $G_0=\mathrm{SO}(Q-w^2,\C)$ acts transitively
on $X$ and preserves cohomology classes. To compute a row of $M$,
translate the source plane $L$ and the entire target section
$L_+\cup L_-$ by a general pair in $G_0\times G_0$.

Each $L\times L_\pm$ has dimension $m$ in the $2m$-dimensional
product. By Kleiman's theorem \cite[Theorem~2(i), (ii)]{Kleiman},
a general translate misses $p^{-1}H$, whose components have dimension
at most $m-1$, and meets the smooth affine graph transversely in
finitely many points, possibly none. Each contributes $+1$, so
$M_{ab}\geq0$. A general translate of $L\times(L_+\cap L_-)$ also
misses $\Gamma$ by dimension. These finitely many dense open
conditions on $G_0\times G_0$ hold for the same pair of translates.

Off the common $(n-1)$-plane of the translated target planes,
the $n$ target hyperplanes cut out a smooth reduced section.
Consequently the row sum counts the simple common zeros of their
pullbacks by $F$ on the affine part $\C^n$ of the source plane.
These equations have degree at most $D$. B\'ezout bounds the
number of zeros by $D^n$, since simple zeros persist under general
perturbations of degree $D$. Expanding $\sigma=\pm(\alpha-\beta)$ gives
\[
 2|d|\leq\sum_{a,b}M_{ab}
 =\int_\Gamma p^*h^n q^*h^n=2\delta_n\leq 2D^n .\qedhere
\]
\end{proof}

\noindent\textit{Remark.}
For $d\ne0$ the estimate $|d|\leq D^n$ also follows from dynamical
degrees. Surjectivity on $\Sigma$ implies dominance. For every $j$,
the graph pullback of $T^j$ on $H^{n,n}(X;\R)$ induces multiplication
by $d^j$ on the quotient by $\ker i^*$, since $T^j$ is regular
near $\Sigma$ and $\int_\Sigma i^*\alpha=\pm1$. For the dynamical
degrees $\lambda_k(T)=\lim_{j\to\infty}\delta_k(T^j)^{1/j}$, the
norm formula and log-concavity \cite[pp.~819, 825]{DN11} give
\[
 |d|\leq\lim_{j\to\infty}
 \big\|(T^j)^*\big\|_{H^{n,n}}^{1/j}
 =\lambda_n(T)\leq\lambda_1(T)^n\leq D^n.
\]
Indeed, homogenize a minimal representative of $f^j$, of degree
at most $D^j$. A general conic section of $X$ misses the base locus
by \eqref{minimal}, so a general hyperplane pulls back to a divisor
of degree $2\delta_1(T^j)\leq2D^j$ on this conic.

\subsection{Parity in dimensions which are powers of two}\label{parity}
The two proofs start with the same correspondence at infinity.
Work over $\R$ and assume $D>0$, the constant case being clear.
The Cartier divisor $q^*H$ defines the cycle $Z=q^*H\cap[\Gamma]$
of dimension $m-1$. Since the affine graph maps into the affine
quadric, $Z$ is supported on $H\times H$. We retain all divisor
multiplicities and write $(\pi_j)_*Z=\mu_j[H]$ for the two
projections. We claim that
\begin{equation}\label{multiplicities}
 \mu_1=D,\qquad \mu_2=\delta_m,\qquad \delta_m\equiv d\pmod2.
\end{equation}

Near the generic point of the source $H$, some $F^h_i$ is a unit
in a local trivialization by \eqref{minimal}, and $p$ is an
isomorphism there. A local equation of the target hyperplane
pulls back to $w^D/F^h_i$ in this chart. Its vanishing order is
$D$. All other components project to proper subsets of the source
$H$, giving $\mu_1=D$. For the second multiplicity intersect
with $m-1$ target hyperplanes. The projection formula \cite[Chapter~2]{Fu} gives
\[
 2\mu_2=\int_Z\pi_2^*(h|_H)^{m-1}
       =\int_\Gamma q^*h^m=2\delta_m,
\]
since $\deg H=2$. In particular this calculation includes any
exceptional components dominating the target $H$.

If $q$ is dominant, $\delta_m$ is its generic degree. There is
a dense open set over which $q$ is finite \'etale by properness
and separability. Remove $H$ and $q(p^{-1}H)$, of dimensions at
most $m-1$. By Zariski density the remaining open set contains a
real point. Its $\delta_m$ preimages lie in the affine graph.
Nonreal points come in conjugate pairs and at real points the
complex differential restricts to a real isomorphism. Counting
preimages modulo two proves the congruence. If $q$ is nondominant,
$\delta_m=0$ and a real point outside its image gives $d=0$.

\smallskip
\noindent\textit{Proof by the first Witt index.}
For $m=2^r$, $r\geq1$, the anisotropic real form $Q$ has dimension
$2^r+1$. By Knebusch \cite[Proposition~7.9, Example~7.10 and
Corollary~7.11]{Kn77}, its anisotropic kernel over $\R(H)$ has
dimension $2^{r+1}-(2^r+1)=2^r-1$. Thus the first Witt index is
$i_1(Q)=\tfrac12((2^r+1)-(2^r-1))=1$.
See also the discussion preceding Corollary~2.4 in \cite{Totaro}.
By Karpenko's theorem \cite[Theorem~6.4]{Ka00}, restated in
\cite[Theorem~3.2]{KM}, the two projection multiplicities of any
degree-zero self-correspondence on such a quadric agree modulo two.
Since $\dim Z=\dim H=m-1$, this applies to $Z$ and gives
\begin{equation}\label{multparity}
 \mu_1\equiv\mu_2\pmod2.
\end{equation}
Together with \eqref{multiplicities} this proves
\eqref{introparity}.

\smallskip
\noindent\textit{A topological proof of \eqref{multparity}.}
For $[a+\mi b]\in H(\C)$ we have $a\perp b$ and $|a|=|b|\ne0$.
The oriented plane spanned by $(a,b)$ is unchanged by complex
rescaling, and an oriented orthonormal basis recovers the point.
Since conjugation reverses orientation, the quotient map is
\[
 \rho:H(\C)\simeq\widetilde{\mathrm{Gr}}_2(\R^{m+1})
 \longrightarrow G=\mathrm{Gr}_2(\R^{m+1})
\]
which forgets the orientation of a plane. Its class is
$w=w_1(\gamma_2)$ for the tautological plane bundle $\gamma_2$
over $G$. We have $\dim_\R G=2m-2$.

Let $P$ be the $(2m-1)$-dimensional space of ordered pairs of
orthogonal unoriented lines in $\R^{m+1}$, with first
Stiefel--Whitney classes $x,y$.
Under the projection $\pi:P\to G$ the bundle $\pi^*\gamma_2$
splits as the sum of the two lines, so $\pi^*w=x+y$.
The fiber is $\R P^1$, on which $x$ integrates to one modulo two.
Hence $\pi_!x=1$.
The two projections to $\R P^m$ give $x^{m+1}=y^{m+1}=0$.
Projection onto the first line has fiber $\R P^{m-1}$, with
$y$ restricting to its generator. Integration along this fiber
and symmetry give
$\int_P x^m y^{m-1}=\int_P x^{m-1}y^m=1$. Consequently in
$\mathbb F_2$ we have
\begin{align*}
 \int_G w^{2m-2}
 &=\int_P x(x+y)^{2m-2}\\*
 &=\binom{2m-2}{m-1}+\binom{2m-2}{m-2}
   =\binom{2m-1}{m}.
\end{align*}
The last coefficient is odd precisely when adding $m$ and $m-1$
in base two produces no carry, equivalently when $m$ is a power
of two. This follows by expanding $(1+z)^{2m-1}$ over $\mathbb F_2$
using the binary digits of $2m-1$. Our calculation includes
$m=2$, where $G\cong\R P^2$ and $w$ generates
$H^1(G;\mathbb F_2)$. For $m\geq4$ compare Stong's computation
of the height of $w_1$ \cite[p.~103]{St82}.
When the characteristic number vanishes, this test gives no
parity constraint.

Proper pushforward of cycles commutes with extension of scalars
to $\C$. Since $H$ is geometrically integral, the multiplicities
$\mu_i$ are therefore unchanged. Decompose $Z_\C$ into irreducible
components with their multiplicities. Components interchanged by
conjugation have equal coefficients and equal degrees under each
projection, so their combined contributions are even.

Each invariant component descends to $\R$. Take a projective
resolution over $\R$ \cite{Hi64} and denote its complex points by
$W$. The induced projections $a_i:W\to H(\C)$ have the same
generic degrees as the original ones by birationality. We assign
degree zero to a nondominant projection. Conjugation $\tau$ acts
freely on $W$ since the $a_i$ are equivariant and
$H(\R)=\varnothing$. Thus we have smooth maps of closed manifolds
of real dimension $2m-2$,
\[
 r_i:W/\tau\longrightarrow G,\qquad r_i([z])=\rho(a_i(z)).
\]
For either $i$ the map $z\mapsto([z],a_i(z))$ identifies
$W\to W/\tau$ with the pullback of $\rho$ by $r_i$. Indeed, the
two points of each orbit map bijectively to the two lifts of its
image. Consequently $r_1^*w=r_2^*w$. If $m$ is a power of two,
$w^{2m-2}$ generates $H^{2m-2}(G;\mathbb F_2)$, so
\[
 \deg_2 r_1=\int_{W/\tau}(r_1^*w)^{2m-2}
          =\int_{W/\tau}(r_2^*w)^{2m-2}=\deg_2 r_2.
\]

Choose $y\in H(\C)$ so that $y,\bar y$ lie in the finite \'etale
loci on the target for all dominant projections and outside the
images of the others. This is possible by intersecting finitely
many dense Zariski open sets and their conjugates. The quotient
maps are local diffeomorphisms, so $\rho(y)$ is a regular value.
The map $a_i^{-1}(y)\to r_i^{-1}(\rho(y))$, $z\mapsto[z]$, is a
bijection since precisely one point of each orbit over $\rho(y)$
maps to $y$ and the other to $\bar y\ne y$. Thus $\deg_2 r_i$
is the generic degree of $a_i$ modulo two.
Summing with the cycle multiplicities proves \eqref{multparity}
and thereby \eqref{introparity}.

\subsection{Quadratic maps}\label{quadsub}
G\'omez Ruiz \cite{GR07} classified polynomial maps of degree at
most two from spheres to $S^2$. A reduction to suspensions for
quadratic maps appears in \cite{MIT67}.

\begin{lem}\label{quadratic}
A polynomial self-map of $S^{2n}$ of algebraic degree at most two
is either an orthogonal transformation or has Brouwer degree zero.
\end{lem}

\begin{proof}
Absorb the constant term into a multiple of $Q$ and write the
map on the sphere as $Ax+B(x)$ with $A$ linear and $B$ homogeneous
quadratic. Comparing $x$ and $-x$ and homogenizing gives
\begin{equation}\label{quadid}
 \langle Ax,B(x)\rangle=0,\qquad
 |B(x)|^2=|x|^2\big(|x|^2-|Ax|^2\big).
\end{equation}
In particular $A$ is a contraction.

First suppose $A$ is invertible. Put $E=\ker(I-A^{\mathrm T}A)$,
$L=E^\perp$. If $L=0$ then $B=0$ and the result follows.
Otherwise take $u\in S(L)$, where $S(L)$ denotes the unit sphere
of $L$. Then $|Au|<1$ and $B(u)\ne0$. For $e\in S(E)$ we have
$B(e)=0$. Comparing the coefficients of $t^2$ in \eqref{quadid}
at $e+tu$ yields
\[
 |(\dif B)_e u|=|B(u)|,\qquad
 \langle Ae,B(u)\rangle=-\langle Au,(\dif B)_e u\rangle .
\]
As $A$ is isometric on $E$, the projection of $B(u)$ onto $AE$
has norm at most $|Au|\,|B(u)|<|B(u)|$. This holds also if $E=0$.
Hence the projection onto $AL=(AE)^\perp$ is nonzero and orthogonal
to $Au$. After normalization it gives an even map $S(L)\to S(AL)$
homotopic to $u\mapsto Au/|Au|$ by normalized linear interpolation.
For $\dim L\geq2$ this is impossible since an even map has even
degree, whereas the latter map has degree $\pm1$. For $\dim L=1$
the orthogonality is already impossible.

Now let $K=\ker A\ne0$, $L=K^\perp$, $W=(\operatorname{im}A)^\perp$
and $k=\dim K=\dim W$. Differentiating the first identity in
\eqref{quadid} at $v\in K$ gives $B(v)\in W$. The second gives
$|B(v)|=|v|^2$. Put $B_0=B|_{S(K)}:S(K)\to S(W)$.
Deform $B(x)$ linearly to $B(\operatorname{pr}_K x)$ in the
formula for $f$ and normalize. This homotopy is well defined since
both terms of the interpolation are perpendicular to $Ax$ and
agree when $Ax=0$. Its endpoint $g$ satisfies
$g\circ(-I_K\oplus I_L)=g$. If $k$ is odd this involution reverses
orientation, giving $\deg f=\deg g=0$.

Suppose $k$ is even and $\deg f\ne0$. Then $g$ is onto. Since
$g^{-1}(S(W))=S(K)$ and $g|_{S(K)}=B_0$, the map $B_0$ is onto.
Choose a preimage $v$ of a regular value by Sard's theorem.
Then $T=(\dif B)_v$ restricts to an isomorphism $K\to W$, since
$(\dif B_0)_v$ is an isomorphism of tangent spaces and $Tv=2B(v)$.
In fact $T$ is injective. If $Th=0$, compare terms of orders one
and two in the norm identity at $v+th$. We obtain
\[
 \langle v,h\rangle=0,\qquad
 |h|^2-\tfrac12|Ah|^2=\langle B(v),B(h)\rangle
 \leq |h|\sqrt{|h|^2-|Ah|^2}.
\]
As $A$ is a contraction, both sides of the inequality are
nonnegative. Squaring gives $|Ah|^4/4\leq0$, so $h\in K$ and $h=0$.

On the other hand, comparison at order two in the orthogonality
identity gives $\langle Ah,Th\rangle=0$ for all $h$. Therefore
$(A|_L)^{\mathrm T}T|_L$ is skew-symmetric on the odd-dimensional
space $L$. A nonzero element of its kernel satisfies $Th\in W=T(K)$,
contradicting injectivity.
\end{proof}

A nonconstant affine self-map of the sphere is orthogonal. Indeed,
for $Ax+b$ the identities give $A^{\mathrm T}b=0$ and
$A^{\mathrm T}A=(1-|b|^2)I$, so $A\ne0$ implies $b=0$.
Thus $D_m(1)=1$, and Lemma~\ref{quadratic} and the quartic give
$3\leq D_m(2)\leq4$. In dimensions which are powers of two,
parity rules out the value three.

\section{The order of growth of the minimum algebraic degree}\label{growth}

\subsection{From the equator to the sphere}
By the \emph{order} of a homogeneous polynomial representative we
mean the common degree of its components, which need not be minimal.
Suppose $W:\R^{2n}\to\R^{2n}$ is such a representative of odd
order $k$, with $|W(v)|=|v|^k$ and Brouwer degree $b$ on $S^{2n-1}$.
Then
\begin{equation}\label{transfer}
 D_{2n}(b)\leq2k-1,\qquad D_{2n}(b+1)\leq2k+2 .
\end{equation}
Indeed, in Section~\ref{all} take $d=k+\varepsilon$ for
$\varepsilon=0,1$ and replace $W_k$ by $W$ in \eqref{Y}.
The norm identity and the suspension homotopy still hold, giving
$\deg Y=(-1)^\varepsilon b$. For $\varepsilon=1$ apply
\eqref{even} and Lemma~\ref{reflection}. The bounds on the
coordinate degrees are unchanged.

\subsection{Polynomial joins}
Eells and Ratto \cite[Chapter~IX]{ER93} study harmonic joins of
eigenmaps. Here we construct a polynomial map of controlled degree
homotopic to the join of a circle power and a homogeneous sphere map.

Let $a,c$ be positive odd integers and let
$T:\C^{j-1}\to\C^{j-1}$, $j\geq2$, be a real homogeneous polynomial
map of order $c$ preserving the unit sphere. Normalize
\[
 B(t)=\lambda\int_0^t s^{c-1}(1-s)^{a-1}\dif s,\qquad B(1)=1.
\]
As in Section~\ref{lat}, the quotients $(1-B)/(1-t)^a$ and $B/t^c$
are positive on $\R$ and have degrees $c-1$ and $a-1$. Write
them as $|P(t)|^2$ and $|L(t)|^2$, respectively. Then
\begin{equation}\label{join}
 (z,y)\longmapsto\big(z^aP(t),L(t)T(y)\big),\qquad t=|y|^2,
\end{equation}
preserves $S^{2j-1}\subset\C\oplus\C^{j-1}$ since the squared
lengths of the two components are $1-B$ and $B$. All monomials
have odd degree at most $a+c-1$, so powers of $|z|^2+|y|^2$
homogenize the map to order $a+c-1$.

In coordinates $(z,y)=(\sqrt{1-t}\,\xi,\sqrt t\,u)$, deform the
phases of $P,L$ to one and $B(t)$ to $t$ as in Section~\ref{all}.
The vanishing lengths at the two ends make this a continuous
homotopy to $(\sqrt{1-t}\,\xi^a,\sqrt t\,T(u))$. Over an interior
value with last angular coordinate regular for $T|_{S^{2j-3}}$,
all preimages lie in the smooth product chart. The local degrees
therefore give $a\deg(T|_{S^{2j-3}})$.

Starting with a circle power and iterating \eqref{join} with odd
positive exponents $a_i$, we obtain from \eqref{transfer}
\[
 D_{2n}\Big(\prod_{i=1}^n a_i\Big)\leq 1+2\sum_{i=1}^n(a_i-1).
\]
In particular $D_{2n}(15)\leq13$ for $n\geq2$ by taking
$3,5$ and all remaining exponents equal to one.

\subsection{A recursion on odd spheres}
For a unit vector $u$ put $H_u=I-2uu^{\mathrm T}$.
Wood's reflection construction \cite{W68} gives, for continuous
$U,V:S^\ell\to S^\ell$, $\ell\geq1$,
\begin{equation}\label{action}
 \deg(H_U V)=
 \begin{cases}
 2\deg U-\deg V,&\ell\ \text{odd},\\
 -\deg V,&\ell\ \text{even}.
 \end{cases}
\end{equation}
Indeed $(u,v)\mapsto H_uv$ has degree $-1$ on the second factor.
For $v=e$, the preimages $\pm e$ of $-e$ have derivatives $\mp2I$
with local signs $(-1)^{\ell+1},+1$. Apply the induced map on
$H_\ell(S^\ell\times S^\ell;\Z)$ to $(\deg U,\deg V)$.

\begin{lem}\label{digit}
Every odd integer $b$ is the Brouwer degree of a homogeneous
polynomial self-map of $S^{2n-1}$ of odd order $k$, where
$k=1$ for $|b|=1$ and
\begin{equation}\label{orderbound}
 k\leq2n(|b|-1)^{1/n}-1\qquad (|b|\geq3).
\end{equation}
\end{lem}

\begin{proof}
Use orthogonal maps for $|b|=1$. For $n=1$ and $|b|\geq3$ the
circle power or its conjugate has order $|b|\leq2(|b|-1)-1$.
Suppose $n\geq2$, $|b|\geq3$ and put $x=(|b|-1)^{1/n}$. Choose
a positive odd integer $M$ nearest to $x$, breaking ties arbitrarily.
Since $M$ is odd there is a unique $r\in\Z$ with
$2r\equiv b\pmod M$ and $2|r|\leq M-1$. Then $b'=(b-2r)/M$ is odd and
\begin{equation}\label{reduced}
 M(|b'|-1)=|b-2r|-M\leq |b|+2|r|-M\leq |b|-1.
\end{equation}
Apply induction on $S^{2n-3}$ to obtain a representative of $b'$
of odd order $k'$. Even for $M=1$, when $r=0$ and $b'=b$, the
dimension decreases. Use \eqref{join} with $a=M$ and postcompose
with a reflection to obtain $V$ of degree $-Mb'$ and order $k'+M-1$.
On $S^{2n-1}$ choose $U$ of degree $r$ and order $|r|$ by
\eqref{power}, reflecting for $r<0$ and taking a constant for $r=0$.
By \eqref{action}, $H_U V$ has degree $2r+Mb'=b$. The homogeneous representative
\[
 |v|^{2|r|}V(v)-2\langle U(v),V(v)\rangle U(v)
\]
has odd order
\begin{equation}\label{orderstep}
 k=k'+M-1+2|r|\leq k'+2(M-1).
\end{equation}

If $|b'|=1$, then $k\leq2M-1\leq2nx-1$ since $M\leq x+1\leq nx$.
Otherwise induction and \eqref{reduced} give
\begin{align*}
 \frac{k+1}{2}
 &\leq(n-1)(|b'|-1)^{1/(n-1)}+M-1\\*
 &\leq(n-1)x(x/M)^{1/(n-1)}+M-1\\*
 &\leq(n-2)x+\frac{x^2}{M}+M-1
 =nx-1+\frac{(M-x)^2}{M}\leq nx.
\end{align*}
Here $(n-1)t^{1/(n-1)}\leq n-2+t$ by concavity for $t>0$,
and $(M-x)^2\leq1\leq M$.
\end{proof}

\begin{proof}[Completion of the proof of Theorem~\ref{bounds}]
It remains to prove the second upper bound. Assume $d>0$ by
reflection and take the largest odd $b\leq d$. If $b=1$, then
$D_{2n}(d)\leq4$ by Theorem~\ref{main}. Otherwise
Lemma~\ref{digit} and \eqref{transfer} give
\[
 D_{2n}(d)\leq2k+2\leq4n(b-1)^{1/n}\leq4n d^{1/n}.\qedhere
\]
\end{proof}

\section{Polynomial approximation and prescribed algebraic degree}\label{approx}

We first show that the orbit of a polynomial map under suitable
polynomial rotations is dense in its smooth homotopy class.
We then vary the constant rotations in a product to prevent
cancellation of its highest terms.

\subsection{Polynomial rotations}
Our use of one-parameter subgroups is related to the approximation
of loops by Pressley and Segal \cite[Proposition~3.5.3]{PS86}.
Fix an orthogonal complex structure $J$ on $\R^m$. For
$x=(t,v)\in S^m\subset\R\oplus\R^m$ put
\begin{equation}\label{auxiliary}
 U_J(x)=(2t^2-1)x+2t(0,Jv).
\end{equation}
The summands are perpendicular, so $|U_J|^2=(2t^2-1)^2+4t^2(1-t^2)=1$.
They have opposite parity and are both nonzero at $t=1/2$.
Thus $U_J U_J^{\mathrm T}$ is not even.

Let $\mathcal P$ be the subgroup of $C^\infty(S^m,\mathrm{SO}(N))$
generated by constant rotations and
\begin{equation}\label{gens}
 H_u C H_u,\qquad C\in\mathrm{SO}(N),\qquad
 u(x)=x\quad\text{or}\quad u(x)=U_J(Rx),\quad R\in\mathrm O(N).
\end{equation}
Every element is polynomial and homotopic to $I$ by joining the
constant rotations to $I$. Let $G$ be its $C^\infty$ closure and set
\[
 \mathfrak l=\{A\in C^\infty(S^m,\mathfrak{so}(N))\mid
                         \exp(sA)\in G\text{ for all }s\in\R\}.
\]
Both $G$ and $\mathfrak l$ are closed and invariant under constant
orthogonal conjugation, since one of $\pm R$ lies in $\mathrm{SO}(N)$.
They are also invariant under orthogonal changes of the source,
by \eqref{gens} and $H_{Rx}=RH_xR^{\mathrm T}$.

The space $\mathfrak l$ is a real Lie algebra. Scalar multiplication
is immediate. For $A,B\in\mathfrak l$ the logarithm of
$\exp(tA)\exp(tB)$ is $t(A+B)+t^2E(t,x)$ with $E$ smooth near
$\{0\}\times S^m$. Taking $t=s/j$ and multiplying the logarithm
by $j$ gives convergence to $s(A+B)$ with all derivatives on the
compact sphere. Exponentiating gives
\[
 \exp(s(A+B))=\lim_{j\to\infty}
       \big(\exp(sA/j)\exp(sB/j)\big)^j\in G .
\]
Conjugating $\exp(sB)$ by $\exp(tA)$ gives
$\exp(tA)B\exp(-tA)\in\mathfrak l$. Taking difference quotients
at zero gives $[A,B]\in\mathfrak l$.

Write $E_{ij}=e_i e_j^{\mathrm T}-e_j e_i^{\mathrm T}$.
The smooth real functions $a$ with $aE_{ij}\in\mathfrak l$ for
all $i\ne j$ form a closed unital algebra $\mathcal A$, since
$[aE_{ij},bE_{jk}]=abE_{ik}$ for distinct indices and $N\geq3$.

\begin{lem}\label{scalar}
Every polynomial on $\R^N$ with real coefficients restricts to
an element of $\mathcal A$.
\end{lem}

\begin{proof}
Every entry of $B\in\mathfrak l$ belongs to $\mathcal A$.
Indeed, averaging $\epsilon_i\epsilon_j D_\epsilon B D_\epsilon$
over all diagonal sign matrices $D_\epsilon$ gives $B_{ij}E_{ij}$,
and permutations move this entry to every position.
For each $u$ in \eqref{gens} we have $H_u E_{ij}H_u\in\mathfrak l$.
Its $(i,j)$ entry is $1-2(u_i^2+u_j^2)$. Using three distinct indices
gives $u_i^2\in\mathcal A$. The same holds for $Tu$ with
$T\in\mathrm O(N)$, since
$H_{Tu}E_{ij}H_{Tu}=T H_u(T^{\mathrm T}E_{ij}T)H_u T^{\mathrm T}$.
Polarization gives $u_i u_j\in\mathcal A$, so $u=x$ supplies
all even polynomials.

For $u=U_J$, some entry of $uu^{\mathrm T}$ has a nonzero odd
part $h$. By source invariance $h(Rx)\in\mathcal A$ for every
$R\in\mathrm O(N)$. As $x_\ell h(Rx)$ is an even polynomial,
$x_\ell h(Rx)^2\in\mathcal A$. Its Haar average is $c x_\ell$, where
$c>0$ is the mean of $h^2$ on the sphere. The average belongs to
$\mathcal A$ since the integrands span a finite-dimensional
subspace. This gives all coordinates.
\end{proof}

Smooth functions on $S^m$ are $C^\infty$ limits of polynomials.
Indeed, extend them smoothly with compact support to $\R^N$ and
convolve with Gaussian approximate identities. The convolutions
converge with all derivatives and extend to entire functions.
On a closed ball containing $S^m$, approximate the $j$th convolution
by a Taylor polynomial to within $1/j$ in $C^j$. Lemma~\ref{scalar}
and closedness now give
\begin{equation}\label{lie}
 \mathfrak l=C^\infty(S^m,\mathfrak{so}(N)).
\end{equation}

\begin{proof}[Proof of Theorem~\ref{density}]
Let $f:S^m\to S^m$ be smooth and $g$ any polynomial self-map of the
same degree, which exists by Theorem~\ref{main}. By the Hopf degree
theorem and relative smooth approximation there is a smooth homotopy
from $g$ to $f$. Subdivide it so that successive maps $u,v$ are
uniformly close. With $w=(u+v)/|u+v|$ we have $H_w H_u u=v$.
For a fine enough subdivision $H_w H_u$ is uniformly close to $I$,
so it has a smooth skew-symmetric logarithm and belongs to $G$
by \eqref{lie}. Multiplying in order gives $f=Pg$ for some $P\in G$.
Hence
\begin{equation}\label{denseorbit}
 f\in\overline{\{P_0g\mid P_0\in\mathcal P\}}^{\,C^\infty}.
\end{equation}
Every map in this orbit is polynomial and homotopic to $g$.
\end{proof}

\subsection{Prescribing the algebraic degree}\label{prescribe}
For a polynomial matrix field we use the same definition of
algebraic degree as for a vector field, taking the maximum over
all entries and then minimizing over representatives.

\begin{lem}\label{generic}
Let $B_1,\ldots,B_\ell$ be polynomial orthogonal matrix fields on
$S^m$ of algebraic degrees $b_1,\ldots,b_\ell$, and let $g:S^m\to S^m$
be polynomial of algebraic degree $D$. For an open dense set of
$(C_1,\ldots,C_\ell)\in\mathrm{SO}(N)^\ell$ we have
\[
 \deg_{\alg}(B_1 C_1\cdots B_\ell C_\ell g)=b_1+\cdots+b_\ell+D.
\]
\end{lem}

\begin{proof}
By \eqref{minimal} the leading parts of minimal representatives
give nonzero matrices and a nonzero column over the fraction field
of $\R[x_1,\ldots,x_N]/(Q)$. Since $N$ is odd, the real span of
$\mathrm{SO}(N)$ contains $\mathrm O(N)$, hence all matrix units
by differences of signed permutations. Given a nonzero matrix
$M$ and a nonzero column $v$ over this field, $MCv\ne0$ for some
matrix unit and thus for some rotation $C$. Working from the right
gives a nonzero leading product for some tuple. Vanishing modulo
$Q$ is a polynomial condition in the finite-dimensional homogeneous
component. Its zero set has empty interior since $\mathrm{SO}(N)^\ell$
is connected and real analytic. Apply \eqref{minimal} again.
\end{proof}

\begin{proof}[Proof of Corollary~\ref{exact}]
For a polynomial unit vector $u$ of positive algebraic degree $b$,
$H_u$ has algebraic degree $2b$, since a nonzero leading entry
modulo $Q$ has nonzero square. By \eqref{action} and the degree of
the antipodal map, $-H_x Cg$ has the same Brouwer degree as $g$
for any rotation $C$. Lemma~\ref{generic} gives a choice increasing
the algebraic degree by two. Iterating from the least degree of
each occurring parity gives the formula for $\mathcal D_m(d)$.

For each residue modulo four occurring in $\mathcal D_m(d)$ choose
a polynomial $g$ of Brouwer degree $d$ realizing that residue.
By \eqref{denseorbit} choose $Pg$ in the interior of $\mathcal U$
with $P\in\mathcal P$. Expand $P$ using \eqref{gens}. The sum $L$
of the degrees of all factors, including $g$, is congruent to
$\deg_{\alg}g$ modulo four since each pair of reflections contributes
$4\deg_{\alg}u$.

Prepend $(H_xH_x)^j=I$, $j\geq0$, raising the sum to $L+4j$.
Combine adjacent rotations and insert identities so each reflection
is followed by a rotation, including the last one before $g$.
A leading rotation preserves degree. By Lemma~\ref{generic} arbitrarily
small perturbations of the intervening rotations realize $L+4j$.
For fixed $j$ the product varies continuously in $C^\infty$, so it
can be kept in $\mathcal U$. With no reflections the degree is
already exact. The even number of reflections preserves the
Brouwer degree by \eqref{action}.

Let $L_0$ be the maximum of the at most four values of $L$.
For any $L'\in\mathcal D_m(d)$ with $L'\geq L_0$, use the
construction in its residue class with $j=(L'-L)/4$.
\end{proof}

\section{Failure of parity in higher dimensions}\label{parityfail}

\subsection{An orthogonal matrix of odd algebraic degree}
Let $m=a+b$ with $a\geq2$ even and $b>0$. Suppose $\R^b$ admits
$a$ pairwise anticommuting orthogonal complex structures
$I_1,\ldots,I_a$. For $x=(t,u,v)\in\R\oplus\R^a\oplus\R^b$ put
$r=|u|^2$, $s=|v|^2$ and $Q=t^2+r+s$. Then $I_u=\sum_j u_jI_j$
is skew-symmetric with $I_u^2=-rI$. For an orthogonal complex
structure $J$ on $\R^a$ set
\[
 Y=(Q-2r,\,2tu,\,2I_u v),\qquad
 F=U_{J\oplus I_1}(x)=(2t^2-1)x+2t(0,Ju,I_1v).
\]
We have $|Y|^2=Q^2$ and $\langle x,Y\rangle=tQ$. Thus $Y$ has
unit length on $S^m$, as does $F$ by \eqref{auxiliary}. Since
$\langle I_1v,I_u v\rangle=u_1s$, on the sphere we obtain
\[
 \langle F,Y\rangle=(2t^2-1)t+4tu_1s.
\]
Consequently the orthogonal matrix field
\[
 B=H_FH_Y=I-2FF^{\mathrm T}-2YY^{\mathrm T}
                 +4F\langle F,Y\rangle Y^{\mathrm T}
\]
has algebraic degree nine. Indeed the first three terms have
degree at most six, and the degree-nine part of the first
diagonal entry of the last term reduces modulo $Q$ to
\[
 4(2t^3)(4tu_1s)(-2r)=-64t^4u_1sr\not\equiv0\pmod Q .
\]
Each factor is nonzero in the integral domain
$\R[x_1,\ldots,x_N]/(Q)$, so \eqref{minimal} applies.
By \eqref{action}, $B$ preserves Brouwer degree. Applying
Lemma~\ref{generic} to $BCg$ gives
\begin{equation}\label{both}
 D\in\mathcal D_m(d)\quad\Longrightarrow\quad
 D+9\in\mathcal D_m(d).
\end{equation}

The hypothesis holds for $a=2,4,8$ and any positive multiple $b$
of $2a$. For $a=2$ use left multiplication by $i,j$ on $\mathbb H$.
For $a=4$ take four of the seven left multiplications $L_i$ by
orthonormal imaginary units of $\mathbb O$. Alternativity gives
$L_u^2=-|u|^2I$ for imaginary $u$, hence anticommutation by
polarization. For $a=8$ use the eight matrices on $\R^{16}$
\[
 \begin{pmatrix}0&L_i\\L_i&0\end{pmatrix},\quad 1\leq i\leq7,
 \qquad
 \begin{pmatrix}0&I\\-I&0\end{pmatrix}.
\]
Take block sums for larger multiples. Thus both parities occur in
every class for even $m$ with $16\nmid m$ and $m\notin\{2,4,8\}$.

\subsection{A cubic of Brouwer degree zero}
Suppose another orthogonal complex structure $K$ anticommutes with
all $I_j$. For $a=2,4$ use the third quaternionic or a fifth
octonionic unit, respectively. Put
\[
 Z=\big(0,\,(Q-2s)Ju+2su,\,
 -(Q-2r)Kv-2rv+2t(K-I)I_u v\big).
\]
The vectors $v,Kv,I_u v,KI_u v$ are pairwise orthogonal. Hence
$\langle x,Z\rangle=2rs-2rs=0$ and
\begin{align*}
 |Z|^2
 &=r\big((Q-2s)^2+4s^2\big)
    +s\big((Q-2r)^2+4r^2\big)+8t^2rs\\*
 &=(r+s)Q^2 .
\end{align*}
Thus $tx+Z$ has unit length on $S^m$ and first coordinate $t^2$,
so it misses the south pole and has Brouwer degree zero.
Its algebraic degree is three by \eqref{minimal}. Indeed,
$K-I$ and, for $u\ne0$, $I_u$ are invertible. The nonzero
trilinear term $2t(K-I)I_u v$ cannot occur in $Q$ times a linear
form. Since a nonconstant affine self-map is orthogonal,
Corollary~\ref{exact} now gives
\[
 \mathcal D_m(0)=\{0\}\cup\{j\in\Z\mid j\geq2\}
 \quad\text{if }m=4\ell+2\ \text{or }8\ell+4,\quad \ell\geq1 .
\]

\subsection{Questions}
Do both parities occur in every class for every even $m$ which is
not a power of two? The case $m=48$ remains beyond this construction.
It also remains to determine the first degree in each nonempty
progression. For instance, does $S^6$ admit a cubic self-map of
Brouwer degree two?

\section*{AI Assistance Disclosure}
ChatGPT (OpenAI) was used to develop the constructions and proofs,
check algebraic calculations, and assist with the literature search
and preparation of the manuscript.

\end{document}